\documentclass[11pt,a4paper]{article}
\usepackage{amsfonts,amsgen,amsmath,amssymb,amsthm,indentfirst}

\theoremstyle{definition}

\newtheorem{claim}{Claim}

\newtheorem{corollary}{Corollary}

\newtheorem{lemma}{Lemma}

\newtheorem{theorem}{Theorem}

\newcounter{mathitem}

\newcommand{\B}{\mathcal{B}}
\newcommand{\F}{\mathcal{F}}
\newcommand{\ex}{\operatorname{ex}}

\begin{document}

\title{\bf\Large Tur\'an numbers for Berge generalized triangles in hypergraphs} 
\author{Minghui Yu$^{a,b}$, D\'aniel Gerbner$^{c,d}$\thanks{Corresponding author. E-mail addresses: mhyu@mail.nwpu.edu.cn (M. Yu), gerbner.daniel@renyi.hu (D. Gerbner)} \\[2mm]
\small $^{a}$School of Mathematics and Statistics, Northwestern Polytechnical University, Xi'an, China\\
\small $^{b}$Xi'an-Budapest Joint Research Center for Combinatorics, Northwestern Polytechnical University, China\\
\small $^{c}$Alfr\'ed R\'enyi Institute of Mathematics, Hungarian Academy of Sciences, Budapest, Hungary\\
\small $^{d}$Department of Computer Science and Information Theory, Faculty of Electrical Engineering and Informatics,\\
\small Budapest University of Technology and Economics, Budapest, Hungary}

\date{}
\maketitle

\begin{abstract}
For hypergraphs $F$ and $H$, we say that $H$ is a Berge copy of $F$ if $V(F)\subseteq V(H)$ and there exists a bijection $\phi:E(F)\to E(H)$ such that $e\subseteq \phi(e)$ for every $e\in E(F)$. We denote the family of Berge copies of $F$ by $\B(F)$. Given $r\geq 2$ and $r-2\geq s\geq 0$, let $T_{r,s}$ denote the $r$-uniform generalized triangle with hyperedge set $\{S\cup\{x\},S\cup\{y\},\{x,y\}\cup Z\}$, where $|S|=r-1$, $|Z|=r-2$, $|S\cap Z|=s$ and $\{x,y\}\cap(S\cup Z)=\varnothing$. 

In this paper, we consider $\ex_k(n,\B(T_{r,s}))$, the maximum number of hyperedges in an $n$-vertex $k$-uniform hypergraph without Berge copies of $T_{r,s}$ for every $k>r\geq3$ and $r-2\geq s\geq 0$. We prove that $n^{r-o(1)}\leq\ex_k(n,\B(T_{r,s}))=o(n^r)$.

\smallskip
\end{abstract}

\section{Introduction}\label{sec:introduction}
The \emph{Tur\'an number} $\ex_k(n,\F)$ of a family $\F$ of $k$-uniform hypergraphs is the largest number of hyperedges in an $n$-vertex $k$-uniform hypergraph that does not contain any member of $\F$ as a subhypergraph. This topic has attracted a lot of researchers since the seminal paper of Tur\'an \cite{T}.

A hypergraph $H$ is a \emph{Berge copy} of another hypergraph $F$ if $V(F)\subseteq V(H)$ and there is a bijection $\phi:E(F)\to E(H)$ such that for each hyperedge $e$ of $F$, $e\subseteq \phi(e)$. Berge copies of graphs were introduced by Gerbner and Palmer \cite{GP}, extending the well-established notion of hypergraph cycles due to Berge \cite{Berge}. The study of Tur\'an problems for Berge copies of hypergraphs was initiated in \cite{BGKKP}. We denote the family of Berge copies of $F$ by $\B(F)$.

Gy\H ori \cite{Gyori} determined the Tur\'an number of Berge triangles for $k=3$ and $k=4$ for sufficiently large $n$. Gr\'osz, Methuku and Tompkins \cite{GMT} proved that for $k\geq 5$ we have $\ex_k(n,\B(K_3))=o(n^2)$. A theorem of Erd\H os, Frankl and R\"odl \cite{EFR} provides the almost matching lower bound $\ex_k(n,\B(K_3))=\Omega(n^{2-\varepsilon})$ for every $\varepsilon>0$.

In this paper we study the Tur\'an number of Berge copies of generalized triangles. For $r\geq 2$ and $r-2\geq s\geq 0$, let $T_{r,s}$ denote the \emph{$r$-uniform generalized triangle} with hyperedge set $\{S\cup\{x\},S\cup\{y\},\{x,y\}\cup Z\}$, where $|S|=r-1$, $|Z|=r-2$, $|S\cap Z|=s$ and $\{x,y\}\cap(S\cup Z)=\varnothing$. Note that $T_{r,s}$ has $2r-s-1$ vertices and three hyperedges. In particular, we write $T_r=T_{r,0}$. Thus $T_2=K_3$ and $T_3=\{123,124,345\}=F_5$. Another notable example is $T_{3,1}=K_4^{3-}$, the 3-uniform hypergraph having all but one of the hyperedges on 4 vertices. Let $K_n^k$ denote the \emph{complete $k$-uniform hypergraph} on $n$ vertices. More generally, observe that $K_t^r$  contains $T_{r,r-2}$ for every $t\geq r+1$, thus our lower bound holds for them.

The Tur\'an problem for generalized triangles has a long history. Pikhurko \cite{P} determined the Tur\'an number of $T_r$ for $r=4$ and all sufficiently large $n$, and Norin and Yepremyan \cite{NY} determined the cases $r=5,6$ for all sufficiently large $n$, building on earlier work of Bollob\'as, Frankl--F\"uredi and Sidorenko \cite{B,FF83,FF89,S}. 

\begin{theorem}\label{thm:main}
Let $k>r\geq3$ and $r-2\geq s\geq 0$. Then
\[n^{r-o(1)}\leq\ex_k(n,\B(T_{r,s}))=o(n^r).\]
\end{theorem}

The lower bound follows from the more general theorem below, and the upper bound is proved in Section \ref{sec:upper}. For a $k$-uniform hypergraph $H$ and $1\leq s\leq k$, let $\partial_s{H}$ be the \emph{$s$-shadow} of $H$ with vertex set $V(H)$ and hyperedge set $\bigl\{S\in\binom{V(H)}{s}:S\subseteq h\text{ for some }h\in E(H)\bigr\}$. 

\begin{theorem}\label{thm:lower} 
Let $k>r\geq2$ and let $F$ be an $r$-uniform hypergraph such that $\partial_2{F}$ contains a clique with vertex set containing at least two hyperedges. Then 
\[\ex_k(n,\B(F))\geq n^r\exp\bigl(-O(\sqrt{\log n})\bigr).\]
\end{theorem}

Note that $T_{r,s}$ corresponds to the case where the clique in the 2-shadow graph has order $r+1$. For the special case $s=r-2$, a lower bound of this type also follows from a result of Alon and Shapira \cite{AS}, who constructed a $k$-uniform hypergraph with the property that any $3(k-r) + r +1$ vertices span fewer than three hyperedges, with $n^{r-o(1)}$ hyperedges. Since a Berge-$T_{r,r-2}$ has $r+1$ vertices in the core, the three hyperedges must be on at most $3(k- r) + r + 1$ vertices, thus this construction is $\B(T_{r,r-2})$-free.

\subsection{Hypergraphs with no exponents and uniformity thresholds}

Frankl and F\"uredi \cite{FF87} presented a 5-uniform hypergraph with no exponent, i.e., where the order of magnitude of the Tur\'an number is not $n^\alpha$ for any $\alpha$. F\"uredi and Gerbner \cite{FG} presented such a hypergraph in every uniformity at least 5. 

Many more examples are known in the case that we forbid multiple hypergraphs. The celebrated (6,3) theorem of Ruzsa and Szemer\'edi \cite{RS78} shows that there is no exponent if we forbid every 3-uniform hypergraph with 3 hyperedges on at most 6 vertices. Note that a linear 3-uniform hypergraph is $(6,3)$-free if and only if it is Berge-$C_3$-free. Moreover, every $(6,3)$-free 3-uniform hypergraph can be made linear by deleting $O(n)$ hyperedges. Thus, there is no exponent if we forbid $\B(C_2)\cup\B(C_3)$, where $C_2$ denotes the multigraph consisting of two copies of the same edge. Equivalently, a Berge-$C_2$ is formed by two hyperedges sharing at least two vertices. This motivates the question: what happens if we forbid the Berge copies of a single (hyper)graph?

In the graph case, Gr\'osz, Methuku and Tompkins \cite{GMT} showed that for any graph $F$, for sufficiently large $k$ we have $\ex_k(n,\B(F))=o(n^2)$. Combined with the lower bound for Berge triangles mentioned earlier, we find that for any graph $F$ that contains a triangle and sufficiently large uniformity, $\B(F)$ does not have an exponent. 

In the hypergraph case, Balko, Gerbner, Kang, Kim and Palmer \cite{BGKKP} showed that for any $r$-graph $F$, for sufficiently large $k$ we have $\ex_k(n,\B(F))=o(n^r)$. Combined with the lower bound given by the result of Alon and Shapira \cite{AS} mentioned earlier, we find that for any $r$-graph $F$ that contains $T_{r,r-2}$ and sufficiently large uniformity, $\B(F)$ does not have an exponent. Our results extend this to $T_{r,s}$ and every uniformity larger than $r$.

Gr\'osz, Methuku and Tompkins \cite{GMT} initiated the study of the \emph{uniformity threshold} of a graph $F$, which is the smallest $k_0$ such that for every uniformity $k\geq k_0$ we have $\ex_k(n,\B(F))=o(n^2)$, and they showed that the uniformity threshold of the triangle is 5. Further uniformity thresholds were obtained for other graphs in \cite{G}. For the $r$-uniform linear triangle $C_3^{+(r-2)}$, Li and Yu \cite{LY} determined the smallest $k_0$ such that $\ex_k(n,\B(C_3^{+(r-2)}))=o(n^2)$ for every $k\geq k_0$, namely, $k_0=5$ if $r=3$ and $k_0=3r-5$ if $r\geq4$. For a general $r$-uniform hypergraph $F$, the uniformity threshold is defined analogously with $o(n^r)$ in place of $o(n^2)$. Theorem \ref{thm:main} implies that the uniformity threshold of $T_{r,s}$ is $r+1$ for $r\geq3$.

\section{The lower bound}\label{sec:lower}
Gowers and Janzer \cite{GJ} proved the following generalized Ruzsa--Szemer\'edi construction.

\begin{theorem}[Gowers and Janzer \cite{GJ}]\label{thm:GJ}
For each $1\leq r<s$ and positive integer $n$, there is an $n$-vertex $s$-partite graph $G$ containing $n^r\exp\bigl(-O(\sqrt{\log n})\bigr)$ copies of $K_s$ such that every $K_r$ is contained in at most one $K_s$.
\end{theorem}

Let $G$ be the graph constructed by Gowers and Janzer \cite{GJ}. We will use a stronger property of $G$ that can be directly obtained from the proof of their Lemma 3.1.

\begin{lemma}\label{lem:localunique}
Let $R$ be a copy of $K_r$ in $G$ whose vertices lie in $r$ distinct parts. For every part $V_a$ not occupied by $R$, there is at most one vertex of $V_a$ adjacent to all vertices of $R$.
\end{lemma}

A proper proof of this lemma would require a lot of definitions. Instead, we remark that the proof of Lemma 3.1 in \cite{GJ} goes by picking $R$ and two vertices in $V_a$ that both extend $R$ to cliques and showing that those vertices must be equal.

\begin{corollary}\label{coro}
Let $R$ be a copy of $K_r$ in $G$ that is contained in a copy $S$ of $K_s$. Then each clique containing $R$ is contained in $S$.
\end{corollary}

Now we are ready to present the proof of Theorem \ref{thm:lower}.

\begin{proof}   
Use the Gowers--Janzer construction with parameters $r$ and $s=k$. Its $k$-partite graph $G$ contains $n^r\exp\bigl(-O(\sqrt{\log n})\bigr)$ copies of $K_k$. We define a $k$-uniform hypergraph $H$ whose hyperedges are the vertex sets of these copies of $K_k$. Suppose that $H$ contains a Berge-$F$. Then $\partial_2{F}$ is contained in $\partial_2{H}$ (which is a subgraph of $G$). Thus, there is a clique in $G$ that contains two hyperedges $h,h'$ of $F$. In the Berge-$F$ they are contained in distinct hyperedges of size $k$, thus they are contained in distinct copies $S$ and $S'$ of $K_k$. Then they both satisfy the assumption of Corollary \ref{coro}. Therefore, $S$ contains $S'$ and $S'$ contains $S$, a contradiction.
\end{proof}

\section{The upper bound}\label{sec:upper}
In this section, we prove the upper bound in Theorem \ref{thm:main}. We first introduce some necessary notation and theorems. Then we consider the case $s=0$ in Lemmas \ref{lem:upper0} and \ref{lem:upper1}, the case $1\leq s\leq r-3$ in Lemma \ref{lem:upper2}, and the case $s=r-2$ in Lemma \ref{lem:upper3}.

For a hypergraph $H$, let $v(H)=|V(H)|$ and $e(H)=|E(H)|$. Given a hypergraph $H$ and a set $S\subseteq V(H)$, we use $d_H(S)$ to denote the number of hyperedges of $H$ containing $S$. We sometimes use $d_H(uv)$ instead of $d_H(\{u,v\})$. For $2\leq k\leq t$, the $t$-vertex $k$-uniform tight path $P_t^k$ consists of vertices $v_1,\ldots,v_t$ and hyperedges $h_i=\{v_i,v_{i+1},\ldots,v_{i+k-1}\}$ for $1\leq i\leq t-k+1$. For a graph $G$ and $S\subseteq V(G)$, we use $N_G(S)$ to denote the set of vertices adjacent to some vertex of $S$. Given a positive integer $m$, we write $[m]=\{1,\ldots,m\}$.

We recall Hall's theorem and the hypergraph removal lemma.

\begin{theorem}[Hall \cite{H}]\label{thm:H}
Let $G$ be a bipartite graph with bipartition $(X,Y)$. Then $G$ has a matching covering every vertex in $X$ if and only if $|N_G(S)|\geq |S|$ for every $S\subseteq X$.
\end{theorem}

\begin{theorem}[R\"odl and Schacht \cite{RS}]\label{thm:RS}
For every $k$-uniform hypergraph $F$ and $\varepsilon>0$, there exists a constant $\delta>0$ such that every $n$-vertex $k$-uniform hypergraph $H$ with fewer than $\delta n^{v(F)}$ copies of $F$ can be made $F$-free by removing fewer than $\varepsilon n^k$ hyperedges.
\end{theorem}

We also use a result about tight trees proved by F\"uredi, Jiang, Kostochka, Mubayi and Verstra\"ete \cite{FJKMV}. Proposition 1.2 in \cite{FJKMV} implies the following theorem.

\begin{theorem}[F\"uredi et al. \cite{FJKMV}]\label{thm:FJKMV}
For $t>k\geq2$, if a $k$-uniform hypergraph $H$ contains no $P_t^k$, then $e(H)\leq(t-k)e(\partial_{k-1}{H})$.
\end{theorem}


\begin{lemma}\label{lem:upper0}
For every $r\geq3$, $\ex_{r+1}(n,\B(T_r))=o(n^r)$.
\end{lemma}

\begin{proof}
Suppose to the contrary that there exists a constant $\varepsilon>0$ such that for arbitrarily large $n$ there is an $(r+1)$-uniform Berge-$T_r$-free hypergraph $H$ on $n$ vertices with $e(H)\geq\varepsilon n^r$. A vertex pair $uv$ is called \emph{light} if $d_H(uv)\leq\binom{r-1}{2}\binom{n-4}{r-3}$, and \emph{heavy} otherwise. Let $H'$ be obtained from $H$ by deleting all hyperedges containing a light pair. Since each light pair belongs to at most $\binom{r-1}{2}\binom{n-4}{r-3}$ hyperedges, $e(H')\geq e(H)-\binom{n}{2}\binom{r-1}{2}\binom{n-4}{r-3}\geq\varepsilon n^r-\varepsilon n^r/2\geq\varepsilon n^r/2$. Here the middle inequality holds for sufficiently large $n$.

\setcounter{claim}{0}
\begin{claim}\label{claim:one}
Every $r$-set is contained in at most one hyperedge of $H'$.
\end{claim}

\begin{proof}
Suppose that there is an $r$-set $R$ contained in two hyperedges $h_1,h_2\in E(H')$. We may assume $h_1=R\cup\{x\}$ and $h_2=R\cup\{u\}$. Choose a vertex $y\in R$ and write $S=R\setminus\{y\}$. Then $|S|=r-1$, $S\cup\{x\}\subseteq h_1$ and $S\cup\{y\}\subseteq h_2$.

Since $\{x,y\}\subseteq h_1\in E(H')$, the vertex pair $xy$ is heavy and $d_H(xy)>\binom{r-1}{2}\binom{n-4}{r-3}$. Moreover, there are at most $\binom{r-1}{2}\binom{n-4}{r-3}$ hyperedges of $H$ that contain $\{x,y\}$ and at least two vertices of $S$. Hence there exists a hyperedge $h_3\in E(H)$ such that $\{x,y\}\subseteq h_3$ and $|h_3\cap S|\leq1$. Since $|h_3|=r+1$, we have $|h_3\setminus(\{x,y\}\cup S)|\geq r-2$. 

We choose an $(r-2)$-set $Z$ from $h_3\setminus(\{x,y\}\cup S)$. Since both $h_1$ and $h_2$ contain all $r-1\geq2$ vertices of $S$ but $|h_3\cap S|\leq1$, $h_3$ is distinct from $h_1$ and $h_2$. Then $h_1,h_2,h_3$ form a Berge-$T_r$, where $S\cup\{x\}\subseteq h_1$, $S\cup\{y\}\subseteq h_2$ and $\{x,y\}\cup Z\subseteq h_3$, a contradiction.
\end{proof}

Let $D=\partial_r{H'}$. Then every hyperedge of $H'$ spans a copy of $K_{r+1}^r$ in $D$. By Claim \ref{claim:one}, every hyperedge of $D$ is contained in exactly one hyperedge of $H'$, so these copies of $K_{r+1}^r$ are pairwise hyperedge-disjoint. We need to delete at least $e(H')\geq\varepsilon n^r/2$ hyperedges from $D$ to make it $K_{r+1}^r$-free. By Theorem \ref{thm:RS}, there exists a constant $\delta>0$ such that $D$ contains at least $\delta n^{r+1}$ copies of $K_{r+1}^r$.

Since each hyperedge of $H'$ contains $r+1$ $r$-sets and every $r$-set is contained in at most one hyperedge of $H'$, we obtain $(r+1)e(H')=e(D)\leq\binom{n}{r}$, so $e(H')=O(n^r)$. Thus, there are only $O(n^r)$ copies of $K_{r+1}^r$ in $D$ whose vertex set forms a hyperedge of $H'$. Since $D$ contains at least $\delta n^{r+1}$ copies of $K_{r+1}^r$, there exists a copy of $K_{r+1}^r$ in $D$ with vertex set $T\notin E(H')$.

For each $t\in T$, we have $T\setminus\{t\}\in E(D)$. By Claim \ref{claim:one}, there is a unique hyperedge $h_t\in E(H')$ such that $T\setminus\{t\}\subseteq h_t$. If $h_{t_1}=h_{t_2}$ for distinct $t_1,t_2\in T$, then $T=(T\setminus\{t_1\})\cup(T\setminus\{t_2\})\subseteq h_{t_1}$. Since $|h_{t_1}|=|T|=r+1$, we have $h_{t_1}=T$, contradicting $T\notin E(H')$. Thus the hyperedges $h_t$, $t\in T$, are pairwise distinct.

We choose three vertices $x,y,z\in T$ and set $S=T\setminus\{x,y\}$. Then $|S|=r-1$, $S\cup\{y\}=T\setminus\{x\}\subseteq h_x$, and $S\cup\{x\}=T\setminus\{y\}\subseteq h_y$. Since $\{x,y\}\subseteq T\setminus\{z\}\subseteq h_z\in E(H')$, the vertex pair $xy$ is heavy and $d_H(xy)>\binom{r-1}{2}\binom{n-4}{r-3}$. Moreover, there are at most $\binom{r-1}{2}\binom{n-4}{r-3}$ hyperedges of $H$ containing $x,y$ and at least two vertices of $S$. Hence there exists a hyperedge $h'\in E(H)$ such that $\{x,y\}\subseteq h'$ and $|h'\cap S|\leq1$. 

We choose an $(r-2)$-set $Z\subseteq h'\setminus(\{x,y\}\cup S)$. Since both $h_x$ and $h_y$ contain all $r-1\geq2$ vertices of $S$ but $|h'\cap S|\leq1$, the hyperedge $h'$ is distinct from $h_x$ and $h_y$. Then $h_x,h_y,h'$ form a Berge-$T_r$, where $S\cup\{y\}\subseteq h_x$, $S\cup\{x\}\subseteq h_y$ and $\{x,y\}\cup Z\subseteq h'$, a contradiction. This finishes the proof of Lemma \ref{lem:upper0}.
\end{proof}

\begin{lemma}\label{lem:upper1}
For every $k>r\geq3$, $\ex_k(n,\B(T_r))=o(n^r)$.
\end{lemma}

\begin{proof}
We prove Lemma \ref{lem:upper1} by induction on $k$. The case $k=r+1$ follows from Lemma \ref{lem:upper0}. For $k\geq r+2$, we assume $\ex_{k-1}(n,\B(T_r))=o(n^r)$ by induction. We first show that $P_{k+r-1}^k$ contains a Berge-$T_r$. Let $P_{k+r-1}^k$ consist of vertices $v_1,\ldots,v_{k+r-1}$ and hyperedges $h_i=\{v_i,\ldots,v_{i+k-1}\}$ for $1\leq i\leq r$. We choose $x=v_k$, $y=v_{k+1}$, $Z=\{v_{k+2},\ldots,v_{k+r-1}\}$ and $S=\{v_2,\ldots,v_r\}$. Since $k\geq r+1$, the sets $\{x,y\}$, $Z$ and $S$ are pairwise disjoint. Moreover, $|Z|=r-2$ and $|S|=r-1$. Then $h_1,h_2,h_r$ form a Berge-$T_r$, where $S\cup\{x\}\subseteq h_1$, $S\cup\{y\}\subseteq h_2$ and $\{x,y\}\cup Z\subseteq h_r$. 

Let $H$ be an $n$-vertex $k$-uniform Berge-$T_r$-free hypergraph. We write $D_0=\{D^i:D\in E(\partial_{k-1}{H}), 1\leq i\leq r-1\}$ and define a bipartite graph $G$ with bipartition $(E(H),D_0)$, where $e\in E(H)$ is adjacent to $D^i\in D_0$ if and only if $D\subseteq e$. For every $E_0\subseteq E(H)$, let $H_0=(V(H),E_0)$ be the subhypergraph of $H$. Since $H$ is Berge-$T_r$-free and $P_{k+r-1}^k$ contains a Berge-$T_r$, every subhypergraph of $H$ is Berge-$T_r$-free and $P_{k+r-1}^k$-free. Theorem \ref{thm:FJKMV} gives $|N_G(E_0)|=(r-1)e(\partial_{k-1}{H_0})\geq e(H_0)=|E_0|$. By Theorem \ref{thm:H}, $G$ has a matching covering $E(H)$.

For each $h\in E(H)$, let $D^i$ be the vertex matched to $h$ and let $\psi(h)=D$. Thus $\psi(h)\subseteq h$. Since the matching uses each vertex $D^i$ at most once, every $D\in E(\partial_{k-1}{H})$ is used for at most $r-1$ hyperedges of $H$. Let $H'$ be the $(k-1)$-uniform hypergraph with $V(H')=V(H)$ and $E(H')=\{\psi(h):h\in E(H)\}$. Hence $e(H')\geq e(H)/(r-1)$.

We claim that $H'$ is Berge-$T_r$-free. Suppose that there are three hyperedges $e_1,e_2,e_3$ of $H'$ that form a Berge-$T_r$. For each $i\in[3]$, we choose $h_i\in E(H)$ with $\psi(h_i)=e_i$. Since $e_1,e_2,e_3$ are distinct, the hyperedges $h_1,h_2,h_3$ are also distinct. Then $h_1,h_2,h_3$ form a Berge-$T_r$ in $H$, where $e_i\subseteq h_i$ for each $i\in[3]$, a contradiction. Thus $H'$ is Berge-$T_r$-free, and hence $e(H)\leq(r-1)e(H')\leq(r-1)\ex_{k-1}(n,\B(T_r))=o(n^r)$.
\end{proof}


\begin{lemma}\label{lem:upper2}
For every $k>r\geq3$ and $r-3\geq s\geq1$, $\ex_k(n,\B(T_{r,s}))=o(n^r)$.
\end{lemma}

\begin{proof}
Let $H$ be an $n$-vertex $k$-uniform Berge-$T_{r,s}$-free hypergraph. For an $s$-subset $A\subseteq V(H)$, the \emph{link} of $A$ in $H$ is a $(k-s)$-uniform hypergraph $L_H(A)=\{h\setminus A:A\subseteq h\in E(H)\}$ on $V(H)\setminus A$. Since $T_{r,s}$ is obtained from $T_{r-s}$ by adding the same $s$ vertices to each hyperedge, if $H$ is Berge-$T_{r,s}$-free then $L_H(A)$ is Berge-$T_{r-s}$-free for every $s$-subset $A\subseteq V(H)$. By double counting, $\binom{k}{s}e(H)=\sum_{A\in\binom{V(H)}{s}}e(L_H(A))$. Since $k>r$ and $r-3\geq s$, we have $k-s>r-s\geq3$. By Lemma \ref{lem:upper1}, 
\[e(H)=\frac{1}{\binom{k}{s}}\sum_{A\in\binom{V(H)}{s}}e(L_H(A))\leq\frac{\binom{n}{s}}{\binom{k}{s}}\ex_{k-s}(n-s,\B(T_{r-s}))=\frac{\binom{n}{s}}{\binom{k}{s}}o((n-s)^{r-s})=o(n^r).\]
This finishes the proof of Lemma \ref{lem:upper2}.
\end{proof}


\begin{lemma}\label{lem:upper3}
For every $k>r\geq3$ and $s=r-2$, $\ex_k(n,\B(T_{r,r-2}))=o(n^r)$.
\end{lemma}

\begin{proof}
Let $H$ be an $n$-vertex $k$-uniform Berge-$T_{r,r-2}$-free hypergraph. A subset of a hyperedge $h\in E(H)$ is called \emph{private} if it is contained in no other hyperedge of $H$, and \emph{public} otherwise.

\setcounter{claim}{0}
\begin{claim}\label{claim:private}
Every hyperedge $h\in E(H)$ contains at least $k-1$ private $(k-1)$-subsets.
\end{claim}

\begin{proof}
Suppose to the contrary that a hyperedge $h\in E(H)$ contains two public $(k-1)$-subsets $h\setminus\{a\}$ and $h\setminus\{b\}$. There are two hyperedges $h_a,h_b\neq h$ such that $h\setminus\{a\}\subseteq h_a$ and $h\setminus\{b\}\subseteq h_b$. If $h_a=h_b$, then $h=(h\setminus\{a\})\cup(h\setminus\{b\})\subseteq h_a$, which implies $h=h_a$, a contradiction. Thus $h_a\neq h_b$.

Since any three distinct $r$-subsets of an $(r+1)$-set form a copy of $T_{r,r-2}$, we can choose an $(r+1)$-set $T\subseteq h$ containing $a,b$, and choose $c\in T\setminus\{a,b\}$. Then three distinct hyperedges $h_a,h_b,h$ form a Berge-$T_{r,r-2}$, where $T\setminus\{a\}\subseteq h_a$, $T\setminus\{b\}\subseteq h_b$ and $T\setminus\{c\}\subseteq h$, a contradiction. 
\end{proof}

\begin{claim}\label{claim:k=r+1}
If $k=r+1$, then $e(H)=o(n^r)$.
\end{claim}

\begin{proof}
By Claim \ref{claim:private}, every hyperedge $h\in E(H)$ contains at least $r$ private $r$-subsets. For each $h\in E(H)$, we choose three such subsets to form a copy $T_h$ of $T_{r,r-2}$. Let $D$ be the $r$-uniform hypergraph with $V(D)=V(H)$ and $E(D)=\bigcup_{h\in E(H)}E(T_h)$. Since every two distinct $T_h$ are hyperedge-disjoint, $3e(H)=e(D)\leq \binom{n}{r}$.

We show that every $T_{r,r-2}$ in $D$ is a $T_h$ for some $h\in E(H)$. Let $e_1,e_2,e_3$ be three hyperedges of a $T_{r,r-2}$ in $D$, and let $h_i$ be the unique hyperedge of $H$ containing $e_i$ for $i\in[3]$. If $h_1,h_2,h_3$ are pairwise distinct, then they form a Berge-$T_{r,r-2}$. Otherwise, by symmetry, we may assume $h_1=h_2=h$. Since $e_1,e_2\subseteq h$ and $|h|=|e_1\cup e_2|=r+1$, we have $e_1\cup e_2=h$. Since $e_3\subseteq e_1\cup e_2$ is a private $r$-subset of $h_3$, we obtain $h_3=h$. Consequently, $e_i\subseteq h$ for $i\in[3]$. By the definition of $D$ and the privacy of the chosen subsets, $e_1,e_2,e_3$ form a copy of $T_h$.

Since every $T_{r,r-2}$ in $D$ is a $T_h$ for some $h\in E(H)$, $D$ contains $e(H)=O(n^r)=o(n^{r+1})$
copies of $T_{r,r-2}$. By Theorem \ref{thm:RS}, we can delete $o(n^r)$ hyperedges from $D$ to obtain a $T_{r,r-2}$-free hypergraph. Since every two $T_h$ are hyperedge-disjoint, we delete at least $e(H)$ hyperedges. Hence $e(H)=o(n^r)$.
\end{proof}

We proceed by induction on $k$. If $k=r+1$, then Claim \ref{claim:k=r+1} gives $\ex_k(n,\B(T_{r,r-2}))=o(n^r)$. For $k\geq r+2$, we assume inductively that Lemma \ref{lem:upper3} holds for $(k-1)$-uniform hypergraphs. By Claim \ref{claim:private}, we can construct a $(k-1)$-uniform hypergraph $H'$ on $V(H)$ by choosing a private $(k-1)$-subset $h'$ for each hyperedge $h\in E(H)$. Since distinct hyperedges of $H'$ are contained in distinct hyperedges of $H$, a Berge-$T_{r,r-2}$ in $H'$ gives one in $H$, so $H'$ is Berge-$T_{r,r-2}$-free. Hence $e(H)=e(H')\leq \ex_{k-1}(n,\B(T_{r,r-2}))=o(n^r)$. This completes the proof.
\end{proof}

\section{Remarks}\label{sec:remark}
For $r\geq2$, let $\mathcal{T}_r$ be the family of all $r$-uniform hypergraphs with three hyperedges $h_1,h_2,h_3$ such that $|h_1\cap h_2|=r-1$ and $h_1\triangle h_2\subseteq h_3$. Note that $\mathcal{T}_r=\{T_{r,s}:0\leq s\leq r-2\}$. We write $\B(\mathcal{T}_r)=\bigcup_{T\in\mathcal{T}_r}\B(T)$.

\begin{theorem}
 For every $r\geq3$ and $k\geq r+1$, 
\[n^{r-o(1)}\leq\ex_k(n,\B(\mathcal{T}_r))=o(n^r).\]   
\end{theorem}

\begin{proof}
For every $T\in\mathcal{T}_r$, the vertices of $h_1\cup h_2$ form a clique of order $r+1$ in $\partial_2 {T}$. Since this clique contains both $h_1$ and $h_2$, the construction in Theorem \ref{thm:lower} contains no Berge copy of any $T\in\mathcal{T}_r$, which gives the lower bound. Since $T_r\in\mathcal{T}_r$, we obtain $\ex_k(n,\B(\mathcal{T}_r))\leq\ex_k(n,\B(T_r))=o(n^r)$ by Theorem \ref{thm:main}.   
\end{proof}

Conlon, Piga and Sch\"ulke \cite{CPS} initiated the study of simplicial Tur\'an problems. Given a downward closed family $F$ of sets, how many hyperedges can a downward closed $F$-free family $H$ on an $n$-element underlying set contain? In particular, for $F$ being the downward closure of $\{123,124,34\}$, they showed the asymptotically sharp result $(2+o(1))\binom{n}{3}/9$. 

We can extend this result to the downward closure of $F_5$. Since the downward closure of $\{123,124,34\}$ is contained in that of $F_5$, the lower bound follows from \cite{CPS}. For the upper bound, let $H$ be a downward closed family containing no copy of the downward closure of $F_5$. Then $H$ cannot contain any set of size at least 5, contains $O(n^2)$ sets of size at most 2 and contains at most $\ex_3(n,F_5)=(2+o(1))\binom{n}{3}/9$ sets of size 3 (see \cite{FF83} for the exact bound on $\ex_3(n,F_5)$ for large $n$). Observe that $H$ contains at most $\ex_4(n,\B(F_5))$ sets of size 4, since the downward closure of any Berge copy of $F_5$ contains a copy of $F_5$. By Theorem \ref{thm:main}, $\ex_4(n,\B(F_5))=o(n^3)$.
Therefore,
\[e(H)\leq O(n^2)+\ex_3(n,F_5)+\ex_4(n,\B(F_5))=\frac{2+o(1)}{9}\binom{n}{3}.\]
This completes the proof of the asymptotically sharp bound.

\medskip
\noindent \textbf{AI statement:} We initially considered the problem of determining $\ex_4(n,\B(F_5))$ and used GPT to find \cite{GJ}, which provides the basis for the lower bound. We proved the upper bound and generalized the lower bound to $T_{r,s}$ without the use of AI.

\medskip
\noindent\textbf{Funding}:
The research of Gerbner is supported by the J\'anos Bolyai research scholarship of the Hungarian Academy of Sciences.

\noindent The research of Yu is supported by the National Natural Science Foundation of China  (No. 12671417).


\end{document}